\documentclass[11pt,letterpaper]{article}
\usepackage[T1]{fontenc}
\usepackage[utf8]{inputenc}
\usepackage{lmodern,amsmath,amssymb,amsthm,booktabs,array,geometry,microtype}
\usepackage{fancyhdr,fancyvrb,needspace,xcolor,tikz}
\usetikzlibrary{arrows.meta}
\definecolor{ink}{HTML}{183A55}
\definecolor{sea}{HTML}{006C70}
\definecolor{grid}{HTML}{91ABB6}
\usepackage[colorlinks=true,urlcolor=sea,citecolor=sea,linkcolor=ink,bookmarksnumbered=true]{hyperref}
\input{glyphtounicode}
\def\archiveDOI{10.5281/zenodo.25569886}
\newcommand{\byline}{%
  \renewcommand{\thefootnote}{\fnsymbol{footnote}}%
  Vance Faber\footnote{Hoquiam, WA.\enspace
    \href{mailto:vance.faber@gmail.com}{\texttt{vance.faber@gmail.com}}}\qquad
  Michael Murphy\footnote{Venice, CA.}\qquad
  Motoo Tange\footnote{University of Tsukuba, Institute of Mathematics.\enspace
    \href{mailto:tange@math.tsukuba.ac.jp}{\texttt{tange@math.tsukuba.ac.jp}}}}
\newcommand{\sig}[1]{\textnormal{\texttt{#1}}}
\newcommand{\PL}{\mathrm{PL}}
\newcommand{\Diff}{\mathrm{Diff}}
\newcommand{\pliso}{\cong_{\PL}}
\newcommand{\diffiso}{\cong_{\Diff}}
\newcommand{\capS}{S^2\times D^2}
\DeclareMathOperator{\lk}{lk}
\fancypagestyle{plain}{\fancyhf{}
\fancyfoot[R]{\small\thepage}}
\newtheorem{theorem}{Theorem}[section]
\newtheorem{lemma}[theorem]{Lemma}
\newtheorem{proposition}[theorem]{Proposition}
\newtheorem{corollary}[theorem]{Corollary}
\theoremstyle{remark}

\newcommand{\topic}[1]{\par\smallskip\noindent\textbf{#1}\enspace}
\newcommand{\arxiv}[1]{\href{https://arxiv.org/abs/#1}{arXiv\textup{:}#1}}
\newcommand{\settitle}[2]{\thispagestyle{plain}\vspace*{-35pt}\begingroup\centering
{\LARGE\bfseries\color{ink}#1\par}\vspace{4pt}
{\large #2\par}\vspace{6pt}
{\normalsize\byline\par}
\endgroup\vspace{0pt}}
\newcommand{\runningtitle}{The Miyazawa homotopy four-sphere is standard}
\hypersetup{pdftitle={The Miyazawa homotopy four-sphere is standard},pdfauthor={Vance Faber, Michael Murphy, Motoo Tange},pdfsubject={The double branched cover of the one-roll spin of P(-2,3,7).}}
\begin{document}
\settitle{The Miyazawa homotopy four-sphere is standard}{The double branched cover of the one-roll spin of $P(-2,3,7)$}
\renewenvironment{abstract}{%
  \par\medskip\begingroup\small
  \leftskip=1em\rightskip=1em\noindent\textbf{Abstract.}\enspace}{\par\endgroup}
\begin{abstract}
We prove that the double cover of $S^4$ branched over the zero-twist, one-roll spin of the pretzel knot $P(-2,3,7)$ is diffeomorphic to $S^4$. We read the roll from two slopes on a torus collar and triangulate the cover. A computer-assisted reduction and a separate move certificate identify it with the standard sphere. The map exchanging sheets is topologically isotopic to the identity and has smooth mapping class of order two. Connected sums of this two-knot give infinitely many involutions on $S^4$. No two are conjugate by a homeomorphism. They fall into just two smooth isotopy classes, according to the parity of the number of summands.
\end{abstract}
\begingroup
\setlength{\parskip}{0pt plus 0.5pt}
\setlength{\abovedisplayskip}{5pt plus 1pt minus 2pt}
\setlength{\belowdisplayskip}{5pt plus 1pt minus 2pt}

\section{The standardness theorem}\label{sec:intro}
Let $J=P(-2,3,7)$. Write $\tau^m\rho^n(J)$ for its spin with $m$ twists and $n$ rolls, and $\Sigma_2(M,F)$ for a double cover branched along $F\subset M$. We use the conventions of Hughes, Kim and Miller~\cite{hkm}. Set
\[
 F=\tau^0\rho^1(J)\subset S^4,\qquad X_0=\Sigma_2(S^4,F).
\]
Miyazawa proved that $X_0$ is a homotopy four-sphere \cite[Theorem~4.44]{miy}. Hughes, Kim and Miller asked whether it is diffeomorphic to $S^4$ \cite[Question~1.4]{hkm}.

\begin{theorem}\label{thm:X}
The piecewise linear \textup{(PL)} structure induced by the given smoothing of $X_0$ is standard. In particular, $X_0$ is diffeomorphic to the standard smooth $S^4$.
\end{theorem}

The deck involution of $X_0$ gives an exotic diffeomorphism of $S^4$. It is topologically isotopic to the identity, yet its smooth mapping class has order two. For connected sums of $F$, the action determines the number of summands, while the smooth mapping class detects only its parity (Corollaries~\ref{cor:family} and~\ref{cor:isotopy}).

\smallskip\noindent\emph{Which manifold do we triangulate?}
To identify $X_0$, we must specify the direction of the roll and the attachment of the cap. We track both, together with the covering map, in a complex $K_0$ of $103{,}744$ four-simplices (pentachora) built in \S\S\ref{sec:model}--\ref{sec:tri}.

\smallskip\noindent\emph{How do we recognize the sphere?}
Once we have identified the cover, we can forget the markings. Using moves that need only preserve the PL type, we reduce $K_0$ to a two-vertex triangulation $G_6$ with six pentachora (\S\ref{sec:reduction}). Its signature specifies the gluings up to relabelling, so the last step can be checked independently.

\begin{theorem}\label{thm:G}
The triangulation $G_6$ with classic Regina isomorphism signature
\[
\sig{gAMLMQaabcdeffff2a+a2avbmaoaxaOb0aUa}
\]
is PL-homeomorphic to the standard four-sphere.
\end{theorem}

\noindent{\small The suffix \sig{Ob0aUa} starts with a capital O. Its third character is zero.}

\begin{corollary}\label{cor:twists}
If $m\equiv 0,2\text{ or }3\pmod 4$, then $\Sigma_2(S^4,\tau^m\rho^1(J))\diffiso S^4$. In particular, the Gluck twist relating the covers for $m=18$ and $m=0$ returns the standard smooth sphere.
\end{corollary}
\begin{proof}
Adding four twists preserves the smooth type of the double cover \cite[Theorem~1.1]{hkm}. Use Theorem~\ref{thm:X} for $m=0$ and Teragaito's unknotted examples for $m=18,19$ \cite{hkm,tera}. Kuhrman obtains $X_0$ by a Gluck twist on the cover for $m=18$ \cite[Corollary~2.9]{kuhr}.
\end{proof}

\endgroup
\section{The gluing that records the roll}\label{sec:model}
Remove a small ball meeting $J$ in a trivial arc. The remaining knotted arc $a\subset B^3$ sweeps out an annulus as we go once around the spin circle. Two disks cap its boundary circles to form the two-knot $F$. The roll enters when we identify the last copy of the ball with the first by a map $R$ that fixes the arc and shears a surrounding torus collar once along the longitude.

For a space $P$ and a homeomorphism $g\colon P\to P$, write
\[
 P\times_g S^1=(P\times[0,1])/\bigl((x,1)\sim(g(x),0)\bigr).
\]
Litherland's description \cite{hkm,lith} then gives
\begin{equation}\label{eq:down}
 (S^4,F)\cong
 \bigl((B^3,a)\times_R S^1\bigr)
 \cup_{\mathrm{id}}\bigl((S^2,\partial a)\times D^2\bigr).
\end{equation}
The two capping disks form $\partial a\times D^2$ inside $S^2\times D^2$. Since $R$ fixes a collar of $\partial B^3$, the cap attaches in product coordinates. The roll is supported in a collar of the interior frontier of a regular neighbourhood of $\partial B^3\cup a$.

\subsection{Which lift occurs?}
The return map $R$ has two lifts to the branched cover of the ball. They differ by the deck involution. The cap determines which one we must use.

Use period-one coordinates $u$ along the preferred zero-linking longitude $\lambda$ and $v$ along the meridian $\mu$. Their order is reversed in \cite[proof of Proposition~2.1]{hkm}. Let $s\in[0,1]$ increase from the tube to the exterior. In these coordinates
\[
 R(u,v,s)=(u+h(s),v,s),
\]
where the smooth function $h$ increases from $0$ to $1$ and is constant near the ends. Let $V=\Sigma_2(S^3,J)$ and let $V_*$ be obtained by removing an invariant open ball about a point of the ramification circle. On the lifted torus the covering projection $q$ and deck involution $\iota$ are
\begin{equation}\label{eq:q}
 q(u,\widetilde v)=(u,2\widetilde v),\qquad
 \iota(u,\widetilde v)=(u,\widetilde v+\tfrac12).
\end{equation}
A meridian exchanges the sheets. The longitude lifts to a closed curve because its linking number is zero. Start the lift at the identity on the tube side. A meridional twist by $h(s)$ then shifts $\widetilde v$ by $h(s)/2$, reaching the deck transformation on the exterior side. A longitudinal roll lifts to a full turn and reaches the identity.

\begin{lemma}\label{lem:lift}
Let $R'$ be the lift fixing the boundary collar of $V_*$. Then
\[
 X_0\diffiso (V_*\times_{R'}S^1)\cup_{\mathrm{id}}(\capS),
 \qquad R'(u,\widetilde v,s)=(u+h(s),\widetilde v,s)
\]
on the lifted torus collar, with $R'$ the identity off that collar.
\end{lemma}
\begin{proof}
The cover of the tangle is $V_*$. For $p\in S^2\setminus\partial a$, the time circle $\{p\}\times S^1$ bounds the disk $\{p\}\times D^2$ in the cap of \eqref{eq:down}, disjoint from the branch surface. Each lift of this circle must therefore close. This selects $R'$ as the return map, since $\iota R'$ interchanges its two starting points. Formula~\eqref{eq:q} gives the displayed lift. The double cover of $S^2$ branched over the two endpoints is $S^2$, so the cap lifts to $\capS$. The two lifts of the boundary identification differ by the deck involution on this sphere, which extends over the cap. We may use the identity lift.
\end{proof}

\subsection{The two boundary slopes}\label{sec:slopes}
To triangulate the collar as a product we transfer the roll to its two attaching maps. We can then read it from the slopes of two circles. Write $t$ for mapping-torus time, of period one, and set
\[
 U=u+t h(s)\pmod 1 .
\]
At $t=1$ this agrees with the $t=0$ coordinate of $R'(u,\widetilde v,s)$. Using the same formula for real $t$ gives a smooth chart across the seam, with inverse given by subtraction. In the product coordinates $(U,\widetilde v,s,t)$ the end maps are
\begin{equation}\label{eq:ends}
 u_{\rm tube}=U\quad(s=0),\qquad u_{\rm ext}=U-t\quad(s=1).
\end{equation}
Follow a point of each adjacent piece for one circuit of time. On the tube side, keeping $u_{\rm tube}$ fixed keeps $U$ fixed. On the exterior side, keeping $u_{\rm ext}$ fixed makes $U$ increase by one. The two time circles therefore have classes $(0,1)$ and $(1,1)$ in the $(U,t)$ coordinates. Their difference is one preferred longitude (Figure~\ref{fig:slopes}).

\begin{center}
\begin{tikzpicture}[x=2.45cm,y=1.83cm,>=Stealth,font=\small]
\foreach \x/\s/\lab/\per in {0/0/Tube/{(0,1)},2.28/1/Exterior/{(1,1)}}{
 \begin{scope}[shift={(\x,0)}]
 \fill[sea!4] (0,0) rectangle (1,1);
 \draw[grid,thin] (0,0) rectangle (1,1);
 \draw[grid!60,densely dotted] (.5,0)--(.5,1) (0,.5)--(1,.5);
 \draw[ink,->] (0,0)--(1.12,0) node[right] {$U$};
 \draw[ink,->] (0,0)--(0,1.14) node[above] {$t$};
 \node[ink] at (.62,1.23) {\lab\ \ $s=\s$};
 \node[below=3pt] at (.5,0) {Periods $\per$};
 \end{scope}}
 \draw[sea,very thick] (.5,0)--(.5,1);
 \draw[sea,very thick,->] (.5,.32)--(.5,.63);
 \draw[sea,very thick] (2.28,0)--(3.28,1);
 \draw[sea,very thick,->] (2.62,.34)--(2.9,.62);
 \foreach \x/\y in {.5/0,.5/1,2.28/0,3.28/1}{\fill[sea] (\x,\y) circle(1.5pt);}
\end{tikzpicture}

\refstepcounter{figure}\label{fig:slopes}%
\parbox{0.92\linewidth}{\small\textbf{Figure~\thefigure.\enspace The roll in a product chart.} Each square is a slice of a boundary three-torus at fixed meridian coordinate. Identify opposite edges. The two loops trace time at fixed longitude in the adjacent pieces.}
\end{center}

For the PL model the profile is $h(s)=s$. The product $ts$ is bilinear. To get a piecewise affine chart, keep its values on the four edges of the $(s,t)$ square and interpolate linearly on each side of the diagonal $s=t$. This gives
\[
 U=u+\min\{s,t\}\pmod 1,\qquad 0\leq t\leq 1 .
\]
The inverse subtracts the same minimum. At $t=1$ we get $u+s$, as the time identification requires. Both end maps in \eqref{eq:ends} are unchanged.

\begin{lemma}\label{lem:compat}
The PL collar with end maps \eqref{eq:ends}, together with compatible triangulations of the product pieces and the identity cap, gives the PL structure underlying the smooth union in Lemma~\ref{lem:lift}.
\end{lemma}
\begin{proof}
Choose compatible PL models of the three-dimensional pieces relative to the marked boundary coordinates \cite{hm,moise}. The smooth chart and the PL chart identify their respective collars with the same product, attached at both ends by the same integral affine maps \eqref{eq:ends}. These maps are simultaneously smooth and PL in the indicated coordinates. Take product triangulations and common subdivisions at the interfaces. The product marking on the puncture boundary is unchanged, so this identification extends over $\capS$.
\end{proof}

For zero twists, reversing the roll gives the same unoriented smooth type. Reverse the time coordinate and extend that reversal over the cap by complex conjugation on $D^2$. We retain the conventions of \cite{hkm} throughout Corollary~\ref{cor:twists}.
\section{Constructing and identifying the triangulated cover}\label{sec:tri}
We build $K_0$ in two steps. First we triangulate the mapping torus of $V_*$, putting the entire roll in a collar. Then we attach the cap along the puncture boundary.

\smallskip\noindent\emph{The mapping torus.}
Take the lifted punctured tube and exterior with $1{,}576$ and $2{,}334$ tetrahedra, respectively. Cross each with a four-edge time circle. For a tetrahedron in its recorded order $[v_0,\ldots,v_3]$ and an edge $j\to j+1$ (indices modulo four), use the four pentachora
\[
 [(v_0,j),\ldots,(v_i,j),(v_i,j+1),\ldots,(v_3,j+1)],\qquad 0\le i\le 3.
\]
The orders agree on shared faces. This gives $25{,}216$ pentachora in the tube and $37{,}344$ in the exterior. On the two ends of the $(U,t,s)$ collar use $3\times4$ grids in longitude and time, with $U=u_{\rm tube}$ at $s=0$ and $U=u_{\rm ext}+t$ at $s=1$ as in \eqref{eq:ends}. Overlay the grids at $s=1/2$ and triangulate each half of the collar. Cross the resulting $696$ tetrahedra with the four-edge lifted meridian circle by the same rule. These $11{,}136$ pentachora implement the shear.

\smallskip\noindent\emph{The cap.}
Split $\capS$ along the equator of $S^2$ and cone the triangulated boundary of each $D^2\times D^2$. Glue the halves by the product map along $\partial D^2\times D^2$, giving $5{,}824$ pentachora. The puncture and cap boundaries triangulate the same marked $S^2\times S^1$ with $96$ and $1{,}792$ tetrahedra. Intersect the tetrahedra in product coordinates and triangulate each intersection by pulling in the recorded order of deck orbits. The common subdivision has $8{,}752$ tetrahedra. Two refinement collars join the boundaries through this subdivision, adding $24{,}224$ pentachora.

The archive program \path{construction/build.py} reproduces $K_0$ from the recorded choices. The complex has $4{,}310$ vertices and $103{,}744$ pentachora. In the output \path{marked_candidate.json.gz}, the five-element sets in \texttt{facets} and their faces specify $K_0$, and \texttt{deck} gives the vertex involution.

\begin{proposition}\label{prop:K}
The PL manifold $|K_0|$ admits $X_0$ with its given smooth structure as a compatible smoothing.
\end{proposition}
\begin{proof}
To apply Lemma~\ref{lem:compat} we identify the cover, the roll and the cap attachment. The supplement (\S\S1--2) details the checks.

\smallskip\noindent\emph{Identifying the punctured cover.}
The knot $J$ is the numerator closure of the ordered sum $T(-1/2)+T(1/3)+T(1/7)$. We assemble the cover from equivariant Seifert pieces. Relative ball replacements preserve the fixed circle, a full subcomplex with the standard local branch model. To identify the knot downstairs, we compare exteriors. In the quotient, remove an open regular neighbourhood of the image of the fixed circle. A combinatorial isomorphism identifies this exterior with that of the signed diagram above. Tracking the boundary curves with Spherogram and SnapPy~\cite{snappy} verifies that the isomorphism respects the meridian and preferred longitude. Meridian filling recovers $(S^3,J)$. Sending the meridian to $1\in\mathbb Z/2$ determines the connected double cover of the exterior, so branched filling gives $V$.

In the compressed cover the join of the fixed edge $[204,228]$ with its normal cycle $(56,150,58,148)$ is a ball containing a trivial branch arc. Removing its interior gives $V_*$.

\smallskip\noindent\emph{Locating the roll.}
Let $N$ be the knot tube downstairs and $E$ its exterior. On their common torus we measure winding along the core and linking with the knot. We restrict integral cocycles from $N$ and $E$, normalized to give $+1$ on the core and on a geometric meridian, respectively. The periods are $\lambda\mapsto(1,0)$ and $\mu\mapsto(0,1)$. Thus $\lambda$ runs once along the core and is null-homologous in $E$, giving the zero framing. Retriangulation preserves the periods, and the lifted edge coordinates satisfy \eqref{eq:q}.

The puncture sphere meets the original cut torus. To keep the shear clear of it, we enlarge the tube by a product collar $0\le r\le3$. Replace the original profile $H_0(r)=r/3$ by $H_1(r)=\max\{0,\min\{r-1,1\}\}$, concentrating the roll in the middle third, where $s=r-1$.

To offset the change of return map, send $u$ to $u+j(r,t)$. Cut the $(r,t)$ rectangle at $r=1,2$ and split each square along its rising diagonal. Interpolate $j$ affinely on the six triangles with $j(r,0)=j(0,t)=j(3,t)=0$ and $j(r,1)=H_0(r)-H_1(r)$. The seam condition is
\[
 j(r,1)+H_1(r)=H_0(r)+j(r,0).
\]
This gives a PL homeomorphism of the mapping tori fixing the ends of the collar and the puncture region. Subtracting $j$ gives the inverse.

The verifier checks the charts, inverses and gluings. For a direct test, take an arc $\gamma$ across the collar from tube to exterior. The verifier follows $R'\gamma$ out and $\gamma$ back and checks that this loop has class $(1,0)$ in the lifted longitude--meridian basis.

\smallskip\noindent\emph{Checking the cap attachment.}
The rational attaching maps on all $1{,}792$ boundary tetrahedra agree with the identity in the specified product coordinates. In particular the angular displacement around the time circle is zero.

The assembly check reconstructs all simplices and verifies the facet gluings, orientations, deck action and local branching. A separate certificate reduces every vertex link to the boundary of a four-simplex by three-dimensional bistellar moves. Thus $K_0$ is a closed combinatorial four-manifold. The three identifications above give precisely the PL model of Lemma~\ref{lem:compat}, proving the proposition.
\end{proof}

\section{Reduction to the standard sphere}\label{sec:reduction}
Only the PL type of the total space matters from here on. We start with ordinary simplicial complexes, then allow \emph{generalized triangulations} in which affine facet gluings may identify distinct faces of one pentachoron.

\subsection{Puncturing and replacing the ball}
\begin{proposition}\label{prop:G}
The underlying PL manifold of $K_0$ is PL-homeomorphic to $G_6$.
\end{proposition}
\begin{proof}
We first simplify the closed complex by bistellar moves \cite{pachner} and edge contractions. Before contracting an edge $xy$ in a complex $K$, the checker verifies equality of the full face sets
\[
 \lk_K(x)\cap\lk_K(y)=\lk_K(xy).
\]
This link condition ensures PL preservation \cite[Theorem~1.4]{nevo}. After $3{,}308$ contractions we have $44{,}620$ pentachora. Another $629{,}874$ contractions and bistellar moves give a closed complex $C$ with face counts
\[
 f(C)=(45,795,2750,3330,1332).
\]
The conversion to a generalized triangulation checks every facet pairing against the ordered simplices of $C$.

Puncturing $C$ lets us simplify the boundary as well as the interior. Remove the interior of the specified pentachoron $\sigma$ and reduce the complement to five pentachora. This gives a PL homeomorphism
\[
 h:C\setminus\operatorname{int}\sigma\longrightarrow T_5.
\]
The replay checks each explicit move and reproduces the labelled gluings after each call to Regina's \texttt{simplify()}. We rely on PL preservation by this routine \cite{burke,regina}, whose internal moves are not recorded individually.

\Needspace{6\baselineskip}
The boundary of $T_5$ is explicitly isomorphic to the one-tetrahedron three-sphere of signature \sig{bkaagj}. Let $B$ be its cone, a PL four-ball. The capping certificate gives a boundary isomorphism $f\colon\partial B\to\partial T_5$. It checks that the two pieces embed, that they meet exactly in the identified boundary, and that the ordered affine subface identifications agree. The resulting union is combinatorially isomorphic to $G_6$.

Why does this recover $C$ even though the boundary triangulation has changed? A PL homeomorphism between the boundaries of two PL balls extends over the balls by coning after subdivision. Here the two balls are $\sigma$ and $B$, and the boundary map is
\[
 f^{-1}\circ h|_{\partial\sigma}\colon \partial\sigma\longrightarrow\partial B.
\]
Gluing its extension to $h$ gives
\[
 |K_0|\pliso |C|\pliso T_5\cup_f B\pliso G_6.
\]
We never need to recognize $T_5$ as a ball.
\end{proof}

\subsection{Recognizing the six-pentachoron triangulation}
The standard PL sphere $S_2$ is the double of a pentachoron, with corresponding facets glued by the identity. Starting from $G_6$ and from $S_2$, we reach the same triangulation $W$ up to relabelling. The second route passes through another six-pentachoron triangulation $S_6$.
\begin{equation}\label{eq:path}
 G_6\xrightarrow{\ 6\,814\ } W
 \xleftarrow{\ 1\,519\ } S_6
 \xleftarrow{\ 103\ } S_2 .
\end{equation}
The arrows indicate the direction of replay, and each label counts moves. To get from $G_6$ to $S_2$, compose the first PL homeomorphism with the inverses of the other two. The supplement (\S3) lists the signatures and move counts.

\begin{proof}[Proof of Theorem~\ref{thm:G}]
Each record specifies source and target signatures, a move and a face index in the canonical decoding of the source. We test admissibility, perform the move and compare the full result with the target. The target signature of each step must equal the source signature of the next.

The paths contain $7{,}842$ Pachner moves and $594$ edge or triangle $2$--$0$ moves. A $2$--$0$ move removes two pentachora about a degree-two face and pairs the exposed facets. Checking the moves as recorded avoids the need for inverse $0$--$2$ insertions. A separate checker tests the link and face-identification conditions for PL preservation \cite{burke,regina} and reconstructs the surviving gluings by composing affine maps through the removed pair.

All $8{,}436$ moves pass. The first path starts at the recapped triangulation of Proposition~\ref{prop:G}. Checking the joins at $W$ and $S_6$ and composing the PL homeomorphisms gives
\[
 G_6\pliso W\pliso S_6\pliso S_2.\qedhere
\]
\end{proof}

\begin{proof}[Proof of Theorem~\ref{thm:X}]
Propositions~\ref{prop:K} and~\ref{prop:G} and Theorem~\ref{thm:G} identify the PL manifold underlying $X_0$ with the standard PL sphere. A compact PL four-manifold has a compatible smoothing unique up to isotopy \cite[Theorem~3.5(2)]{fnop} (see also \cite[Part~II, Theorem~4.2]{hm}). Hence \mbox{$X_0\diffiso S^4$}.
\end{proof}

\clearpage
\section{Consequences for branched covers and involutions}\label{sec:conseq}
We return to the original branched cover to study the action on the standard sphere.

\begin{corollary}\label{cor:family}
Let $F_r$ be the connected sum of $r\ge1$ copies of $F$. Then $Y_r=\Sigma_2(S^4,F_r)\diffiso S^4$. Write $\iota_r$ for the deck involution transported to $S^4$ by an orientation-preserving diffeomorphism. No two of these involutions are topologically conjugate, even allowing orientation reversal. None preserves a metric of positive scalar curvature.
\end{corollary}
\begin{proof}
A summing ball meeting the branch surface in a trivial disk lifts to a four-ball. Thus $Y_r\diffiso\#^r X_0\diffiso S^4$ by Theorem~\ref{thm:X}. A reflection corrects the orientation if needed.

A conjugacy descends to a homeomorphism of quotient pairs $(S^4,F_r)\to(S^4,F_s)$. We recover $r$ from the complement. For a knot $L$ in $S^3$ or a two-knot in $S^4$, let $\widetilde E_L$ denote the infinite cyclic cover of its exterior. The exterior is homotopy equivalent to the complement. A homeomorphism of complements preserves the kernel of abelianization even if it reverses a meridian, so it preserves $d(L)=\dim_{\mathbb Q} H_1(\widetilde E_L;\mathbb Q)$.

Teragaito identifies the first Alexander modules of $F$ and $J$ \cite[Theorem~1]{roll}. For a classical knot, $d$ equals the breadth of the Alexander polynomial. Indeed, the rational Alexander module is torsion over $\mathbb Q[t,t^{-1}]$, and each cyclic summand contributes the breadth of its order. The polynomial of $J$ has exponents ranging from $0$ to $10$ \cite[Example~4.1]{upsilon}, so $d(F)=d(J)=10$.

In a connected sum of two-knots, the separating three-sphere meets the knot in an unknot. The unknot exterior is a solid torus whose core is a meridian. Each side contains this meridian, so its lift is connected. The solid torus lifts to $\mathbb R\times D^2$. Restoring a trivial disk to either side adds $D^2\times S^1\times[0,1]$ along this solid torus. Its lift is contractible since the circle is a meridian. Thus restoration leaves the first homology of each lift unchanged. Mayer--Vietoris gives additivity of $d$, so $d(F_r)=10r$ and $r=s$.

Miyazawa's formula for the Real Bauer--Furuta degree gives $|\deg(F_r)|=|\deg(F)|^r=3^r$ \cite[Theorem~4.32 and Proposition~3.6]{miy}. An invariant positive-scalar-curvature metric would force this absolute degree to be one \cite[proof of Theorem~4.46]{miy}.
\end{proof}

This realizes Miyazawa's family \cite[Theorem~1.7]{miy} on the standard sphere. After equivariant connected sum with complex conjugation on $\overline{\mathbb{CP}}^{\,2}$, the actions become topologically conjugate and remain smoothly inequivalent \cite[\S11]{bar}. Baraglia extends the construction in \cite[Theorem~1.2]{bar}.

\begin{corollary}\label{cor:conic}
For a smooth complex conic $Q\subset\mathbb{CP}^2$ and $r\ge 1$, the double cover branched along Miyazawa's locally knotted conic $Q\# F_r$ is diffeomorphic to $S^2\times S^2$.
\end{corollary}
\begin{proof}
The quotient of $\mathbb{CP}^1\times\mathbb{CP}^1$ by interchange of the factors is $\operatorname{Sym}^2(\mathbb{CP}^1)\cong\mathbb{CP}^2$, with branch locus the image of the diagonal, a conic. Using the same summing-ball argument as above gives
\[
 \Sigma_2(\mathbb{CP}^2,Q\# F_r)
 \diffiso (S^2\times S^2)\#Y_r
 \diffiso S^2\times S^2.\qedhere
\]
\end{proof}
Min discusses these conics \cite[Theorem~4.42]{miy} just after \cite[Theorem~1.1]{min} and uses a different two-knot.

\topic{Other four-manifolds.}
Jo and Tagliente's $\Sigma$ in \cite[\S2.2]{jt} is $X_0$. Summing with $\Sigma$ preserves oriented diffeomorphism type. Their Theorems~1.1 and~1.2 on involutions and branch surfaces thus hold without the non-spin hypothesis, all other hypotheses unchanged \cite[Remark~1.10]{jt}.

\clearpage
\topic{Isotopy of the deck involutions.}
A conjugacy identifies two actions by a single change of coordinates. A smooth isotopy joins two maps through diffeomorphisms that need not be involutions. The infinitely many actions of Corollary~\ref{cor:family} give just two smooth isotopy classes.

Kang, Park and Taniguchi use a Cappell--Shaneson two-knot in \cite[\S5.1]{kpt}. We use $F_r$. Let $\mathcal R^+(S^4)$ be the space of positive-scalar-curvature metrics with the $C^\infty$ topology.

\begin{corollary}\label{cor:isotopy}
Every $\iota_r$ is topologically isotopic to the identity. In $\pi_0\Diff^+(S^4)$,
\[
 [\iota_r]=[\iota_1]^r,\qquad [\iota_1]\text{ has order two}.
\]
Thus $\iota_r$ is smoothly isotopic to the identity exactly when $r$ is even. For every $g\in\mathcal R^+(S^4)$, the metrics $g$ and $\iota_r^*g$ belong to the same connected component of $\mathcal R^+(S^4)$ exactly when $r$ is even.
\end{corollary}

\begin{proof}
For a two-knot in $S^4$ the Miyazawa invariant of \cite[Definition~3.3 and Remark~3.4]{kpt} is the absolute degree computed in the proof of Corollary~\ref{cor:family}. Hence
\[
 \mathfrak M(S^4,F_r)=3^r,\qquad
 \mathrm{LM}_{S^4}(\iota_r)\equiv\frac{9^r-1}{8}\equiv r\pmod 2
\]
by \cite[Theorem~1.6]{kpt}, since $(9^r-1)/8=\sum_{j=0}^{r-1}9^j$. The Lin--Mukherjee invariant vanishes on the identity class \cite[Theorem~2.7]{kpt}. Since $\mathrm{LM}_{S^4}(\iota_1)=1$ and $\iota_1^2=\mathrm{id}$, $[\iota_1]$ has order two.

We adapt Kang, Park and Taniguchi's argument for equal summands \cite[Lemma~5.6]{kpt} to prove that for any $a,b\ge1$,
\[
 [\iota_{a+b}]=[\iota_a][\iota_b].
\]
The deck map acts by a half-turn on the normal plane to the fixed sphere. Reducing the angle to zero near the gluing sphere lets us treat the two summands separately. In charts with covering map $(z,w)\mapsto(z,w^2)$, remove the lifts of small round balls and glue by $(z,w)\mapsto(\bar z,w)$. Keep the deck map fixed outside the charts. On both sides use the isotopy
\[
 (z,w)\longmapsto\bigl(z,e^{\pi i(1-t\chi)}w\bigr),\qquad 0\le t\le 1,
\]
where $\chi$ is a smooth function of $|z|^2+|w|^4$, equal to one near the lifted summing ball and zero outside the chart. The rotations preserve this radial parameter and commute with the gluing reflection. They give an isotopy from the deck map to a map equal to the identity near the seam.

Each punctured summand is a disk by Corollary~\ref{cor:family} and the disk theorem \cite[Ch.~8, \S3]{hirsch}. The endpoint is a product of two maps supported in disjoint disk interiors. Identify the summand and the sum with $S^4$ preserving orientation. By the disk theorem the two inclusions of each disk are ambiently isotopic. Extending each map by the identity thus recovers its original class. This proves the product formula. Induction gives $[\iota_r]=[\iota_1]^r$, which is trivial exactly for even $r$.

On a single sphere the same rotation makes $\iota_r$ the identity near one ball. Apply Alexander's trick on the complementary disk to obtain the topological isotopy. For odd $r$, $\mathrm{LM}_{S^4}(\iota_r)=1$, so \cite[Lemma~2.8]{kpt} puts $g$ and $\iota_r^*g$ in different components. For even $r$, pulling $g$ back along a smooth isotopy gives a path between them.
\end{proof}

For example, $\iota_2$ is smoothly isotopic to the identity. Its pullback preserves every component of $\mathcal R^+(S^4)$, yet fixes no metric in that space.

\clearpage
\topic{Computational data.}
The computational supplement and verification archive are available on Zenodo
(version~1.0, \href{https://doi.org/\archiveDOI}{\texttt{\archiveDOI}}).
They include the construction programs, marked triangulation, certificates, software requirements, checkers and replay reports.

\topic{Acknowledgements.}
We used AI tools from OpenAI and Anthropic extensively for exploration, programming, review and writing, and Google Gemini for editorial suggestions. We take responsibility for the mathematics and for verifying and interpreting the computations.


\begin{thebibliography}{99}\small
\setlength{\itemsep}{1pt plus 0.25pt}
\bibitem{bar} D. Baraglia, \href{https://doi.org/10.1142/S0129167X2650028X}{\emph{Exotic embedded surfaces and involutions from Real Seiberg--Witten theory}}, Internat. J. Math. \textbf{37} (2026), no.~4, 2650028, 57 pp. Numbering follows \arxiv{2504.00281v2}.
\bibitem{burke} R.~A. Burke, \emph{Practical software for triangulating and simplifying 4-manifolds}, J. Comput. Geom. \textbf{16} (2025), no.~2, 109--144. See also \arxiv{2402.15087v1}, \S4.1 and Appendix~C.
\bibitem{regina} B.~A. Burton, R. Budney, W. Pettersson et al., \emph{Regina, software for low-dimensional topology}, version 7.4.1. \url{https://regina-normal.github.io/}
\bibitem{snappy} M. Culler, N.~M. Dunfield, M. Goerner and J.~R. Weeks, \emph{SnapPy, a computer program for studying the geometry and topology of 3-manifolds}, version 3.3.2, with Spherogram 2.4.1. \url{https://snappy.computop.org/}
\bibitem{fnop} S. Friedl, M. Nagel, P. Orson and M. Powell, \href{https://nyjm.albany.edu/m/2025/6p.pdf}{\emph{The foundations of four-manifold theory in the topological category}}, NYJM Monographs \textbf{6} (2025), 1--152.
\bibitem{hirsch} M.~W. Hirsch, \href{https://doi.org/10.1007/978-1-4684-9449-5}{\emph{Differential Topology}}, Graduate Texts in Mathematics 33, Springer, 1976.
\bibitem{hm} M.~W. Hirsch and B. Mazur, \emph{Smoothings of Piecewise Linear Manifolds}, Annals of Mathematics Studies 80, Princeton University Press, 1974.
\bibitem{hkm} M. Hughes, S. Kim and M. Miller, \emph{Branched covers of twist-roll spun knots and turned twisted tori}, \arxiv{2402.11706v3} (2025).
\bibitem{jt} W. Jo and S. Tagliente, \emph{Exotic involutions on irreducible 4-manifolds from Real Seiberg--Witten theory}, \arxiv{2610.40802v1} (2026).
\bibitem{kpt} S. Kang, J. Park and M. Taniguchi, \emph{Exotic diffeomorphisms and psc metrics on the 4-sphere}, \arxiv{2611.37808v1} (2026).
\bibitem{kuhr} J. Kuhrman, \emph{More exotic $\mathbb{RP}^2$-knots and homotopy spheres}, \arxiv{2507.03798v1} (2025).
\bibitem{lith} R.~A. Litherland, \emph{Deforming twist-spun knots}, Trans. Amer. Math. Soc. \textbf{250} (1979), 311--331.
\bibitem{min} J. Min, \emph{Infinitely many exotic involutions on $S^2\times S^2$}, \arxiv{2612.24478v1} (2026).
\bibitem{miy} J. Miyazawa, \emph{A gauge theoretic invariant of embedded surfaces in 4-manifolds and exotic $P^2$-knots}, \href{https://annals.math.princeton.edu/articles/22891}{Ann. of Math., to appear}. Numbering follows \arxiv{2312.02041v1} (2023).
\bibitem{moise} E.~E. Moise, \emph{Affine structures in 3-manifolds. V. The triangulation theorem and Hauptvermutung}, Ann. of Math. (2) \textbf{56} (1952), 96--114.
\bibitem{nevo} E. Nevo, \emph{Higher minors and van Kampen's obstruction}, Math. Scand. \textbf{101} (2007), 161--176.
\bibitem{pachner} U. Pachner, \emph{P.L. homeomorphic manifolds are equivalent by elementary shellings}, European J. Combin. \textbf{12} (1991), 129--145.
\bibitem{roll} M. Teragaito, \href{https://doi.org/10.1017/S0305004100075794}{\emph{Roll-spun knots}}, Math. Proc. Cambridge Philos. Soc. \textbf{113} (1993), 91--96.
\bibitem{tera} M. Teragaito, \emph{Twist-roll spun knots}, Proc. Amer. Math. Soc. \textbf{122} (1994), 597--599.
\bibitem{upsilon} M. Teragaito, \href{https://nyjm.albany.edu/j/2025/31-16p.pdf}{\emph{Hyperbolic $L$-space knots and their upsilon invariants}}, New York J. Math. \textbf{31} (2025), 438--464.
\end{thebibliography}
\end{document}